\documentclass[11pt]{amsart}
\usepackage{amsmath,amssymb,amsthm,mathtools}
\usepackage[colorlinks=true,linkcolor=blue,citecolor=blue,urlcolor=blue]{hyperref}
\usepackage[margin=1.0in]{geometry}

\newtheorem{theorem}{Theorem}[section]
\newtheorem{lemma}[theorem]{Lemma}
\newtheorem{proposition}[theorem]{Proposition}

\theoremstyle{definition}

\theoremstyle{remark}

\newcommand{\cA}{\mathcal A}

\DeclareMathOperator{\SVT}{SVT}

\DeclareMathOperator{\diag}{diag}

\title{On the ring of stable Grothendieck polynomials}
\author{Alibek Adilzhan, Alimzhan Amanov, Damir Yeliussizov}

\address{Kazakh-British Technical University, Almaty, Kazakhstan}
\email{\href{mailto:alibek.adilzhanov@gmail.com}{alibek.adilzhanov@gmail.com}}
\email{\href{mailto:alimzhan.amanov@gmail.com}{alimzhan.amanov@gmail.com}}
\email{\href{mailto:yeldamir@gmail.com}{yeldamir@gmail.com}}

\date{}

\begin{document}

\begin{abstract}
We obtain some structural results about the ring of stable Grothendieck polynomials which is as a $K$-theoretic extension of the ring of symmetric functions. 
  We prove that it is not a polynomial ring, but its certain localization is a Laurent polynomial ring with algebraically independent generators given by row and column elements. 
These results answer questions of Buch about structure of this ring. 
\end{abstract}

%  We prove that $\Gamma$ is not a polynomial ring, but its localization $\Gamma[t^{-1}]$ for $t = 1 - G_1$ is a Laurent polynomial ring with free generators $t^{\pm 1}$, column and row elements. 

%\keywords{Stable Grothendieck polynomials, symmetric functions, algebraic independence, localization, unique factorization domain}
%\subjclass[2020]{05E05, 13A05, 14M15}

\maketitle

\section{Introduction}\label{sec:intro}

{\it Stable Grothendieck polynomials} are $K$-theoretic extensions of Schur polynomials, originally due to Fomin and Kirillov \cite{fk1, fk2}. Buch \cite{Buch} studied stable Grothendieck polynomials, %directly related them to $K$-theory of Grassmannians, 
and also raised some questions about their ring structure which we address in this note. 

A remarkable result from \cite{Buch} states that there is a commutative subring of the completion $\widehat\Lambda$ (by degree filtration) of the ring of symmetric functions given by  
\[
 \Gamma :=\bigoplus_{\lambda}\mathbb Z \cdot G_\lambda %\subset \widehat\Lambda
\]
with the basis of stable Grothendieck polynomials $\{G_{\lambda} \}$, whose integral structure constants relate to $K$-theory of Grassmannians.  
The special element
$t :=1-G_{1}=\prod_{i} (1 - x_i)$ 
plays an important role in this ring.  

%This paper proves the following two results.

%[Say the localization ring is a Hopf algebra, while $\Gamma$ is a bialgebra.]

In this note, we obtain the following two contrasting results about structure of the ring $\Gamma$, answering questions raised by Buch \cite{Buch}. 

\begin{theorem}[$\Gamma_t$ is a Laurent polynomial ring]
  \label{thm:B}
The localization $\Gamma_t:=\Gamma[t^{-1}]$ is the Laurent polynomial ring 
$\mathbb Z[t^{\pm 1}, G_{n}, G_{1^{n}} : n \ge 2]$ on algebraically independent generators $\{t, G_{n}, G_{1^{n}} : n \ge 2\}$. 
\end{theorem}

\begin{theorem}[$\Gamma$ is not a polynomial ring]\label{thm:C}
The %(unlocalized) 
  ring $\Gamma$ is not isomorphic as a $\mathbb Z$-algebra to any polynomial ring over $\mathbb Z$. 
%$\mathbb Z[X_i:i\in I]$ for any set $I$ (finite or infinite).
\end{theorem}

%These results answer questions raised by Buch \cite{Buch} about ring structure of $\Gamma$. 

\section{Preliminaries}\label{sec:prelim}

We work in the ring $\Lambda$ of symmetric functions and in its degree
completion $\widehat\Lambda$.  The elementary and complete homogeneous
symmetric functions are $e_n$ and $h_n$, with $e_0=h_0=1$ and $e_n=h_n=0$
for $n<0$.  
%Their generating series are
%\[
% E(z)=\sum_{n\geq0}e_nz^n=\prod_{i\geq1}(1+x_iz),\qquad
% H(z)=\sum_{n\geq0}h_nz^n=E(-z)^{-1}.
%\]

The signed set-valued tableaux definition \cite{Buch} for $G_{\lambda}$ (whose lowest degree component is Schur polynomial $s_{\lambda}$) is
\begin{equation*}\label{eq:Gdef}
 G_\lambda(x_1, x_2, \ldots)=\sum_{T\in\SVT(\lambda)}(-1)^{|T|-|\lambda|}x^T = s_{\lambda} + \text{higher degree terms} \in \widehat\Lambda.
\end{equation*}
%A one-box tableau may contain any nonempty finite set of positive indices, so
We have 
\begin{equation*}\label{eq:t}
 %G_1=e_1-e_2+e_3-\cdots=1-E(-1),\quad 
  t = 1- G_1=\prod_{i\geq1}(1-x_i), \qquad 
   t^{-1}=\sum_{n\geq0}h_n.
\end{equation*}
%Hence,
%\begin{equation}\label{eq:tinv}
% t^{-1}=H(1)=\sum_{n\geq0}h_n.
%\end{equation}
We have the following single-row Schur expansion, due to Lenart
\cite{Lenart}:
\begin{equation*}\label{eq:rowexp}
 G_n := G_{(n)} =\sum_{j\geq0}(-1)^j s_{(n,1^j)}, \qquad n\geq 1.
\end{equation*}
Using these expansions we obtain the following useful relations: 
\begin{equation}\label{eq:rowdiff}
 t h_n= G_{n}-G_{{n+1}}, \qquad 
%\end{equation}
%Consequently,
%\begin{equation}\label{eq:hmembership}
 h_n=t^{-1}(G_{n}- G_{{n+1}}),
%\end{equation}
%\begin{equation*}\label{eq:rowriemann}
 %G_1=1-t,
  \qquad
 G_n=1-t\sum_{j=0}^{n-1}h_j,\qquad n\geq 1.
\end{equation}
We also use the known Jacobi--Trudi-type formula for stable Grothendieck functions.  Let
\begin{equation}\label{eq:Bdef}
 F^{(r)}_{p} :=\sum_{k\geq0}(-1)^k\binom{r+k-1}{k}e_{p+k},
 \qquad r\geq 1,\ p\in\mathbb Z.
\end{equation}
Then, with $\lambda'$ the conjugate partition, %and $a=\lambda_1$,
\begin{equation}\label{eq:JT}
 G_\lambda=
 \det\left[F^{(\lambda'_i)}_{\lambda'_i-i+j}\right]_{1\leq i,j\leq \lambda_1}.
\end{equation}
In particular, we have $G_{1^r} = F^{(r)}_{r}$. This determinantal formula can be found in \cite[Sec.~10]{Yeliussizov}, see also \cite{hwang} for more general formulas.

Define the following continuous graded algebra homomorphism $\pi_m$ on $\widehat\Lambda$ given on elementary symmetric function generators by   
\[
 \pi_m(e_i)=
 \begin{cases}
  e_i, & i\leq m,\\
  0,& i > m.
 \end{cases}
\]
So that image expressions that we consider will become ordinary polynomials in
$e_1,\ldots,e_m$.  

\section{Algebraic independence of rows and columns}\label{sec:AI}

\begin{proposition}\label{thm:A}
The elements of
$
 \{G_n : n \ge 1 \} \cup \{G_{1^{n}}:n \ge 2\}
$
  are algebraically independent over $\mathbb Z$.
%Equivalently, any of its finite subsets is algebraically independent.
\end{proposition}

%\subsection{The Jacobian criterion}

We use the following well-known Jacobian criterion for algebraic independence. 

\begin{lemma}\label{lem:jacobian}
Let $f_1,\ldots,f_M\in\mathbb Q[u_1,\ldots,u_M]$.  If
\[
 \det\left(\frac{\partial f_i}{\partial u_j}\right)_{i,j=1}^{M}
\]
is a nonzero polynomial, then $f_1,\ldots,f_M$ are algebraically
independent over $\mathbb Q$.
\end{lemma}

%\begin{proof}
%Suppose $P(f_1,\ldots,f_M)=0$ for a nonzero polynomial $P$, and choose $P$ of least total degree.  Differentiate to obtain
%\[
% \sum_{i=1}^{M}
%  \frac{\partial P}{\partial Y_i}(f_1,\ldots,f_M)
%  \frac{\partial f_i}{\partial u_j}=0
% \qquad(1\leq j\leq M).
%\]
%The Jacobian is invertible over $\mathbb Q(u_1,\ldots,u_M)$, so every evaluated partial derivative of $P$ vanishes.  In characteristic zero, some partial derivative is a nonzero polynomial of smaller degree, a contradiction.
%\end{proof}

%It is enough for the determinant to be nonzero at one point.

\begin{proof}[Proof of Proposition~\ref{thm:A}]
Fix $N\geq2$. %and set $M=2N-1$.  
We show that the images of
\[
 G_1,\ldots,G_N, G_{1^2},\ldots, G_{1^N}
\]
after applying $\pi_{2N-1}$ are algebraically independent, and hence these elements are algebraically independent as well.
Instead of differentiating the row elements directly, we instead show this for the intermediate family
\begin{equation*}\label{eq:intermediate}
 h_1,\ldots,h_{N-1},t, G_{1^2},\ldots, G_{1^N},
\end{equation*}
and consider its Jacobian. This is justified from \eqref{eq:rowdiff} %since 
%the
%single-row expansion and Pieri rule give
%\[
% G_n-G_{n+1}=t h_n,
%\]
%and hence
%we have 
%\begin{equation*}\label{eq:rowriemann}
% G_1=1-t,\qquad
% G_n=1-t\sum_{j=0}^{n-1}h_j,\qquad n\geq 1,
%\end{equation*}
%  or equivalently, 
%  $$
%t = 1 - G_1, \qquad h_j = t^{-1}(G_{j} - G_{j+1}), \quad 1 \le j \le N-1,
%  $$
%  which follow from \eqref{eq:rowexp}, 
which gives $\mathbb{Q}(h_1, \ldots, h_{N-1}, t) = \mathbb{Q}(G_1, \ldots, G_{N})$.
  
Order the variables as
$
 (e_1,\ldots,e_{N-1}\;;\;e_N,\ldots,e_{2N-1}).
$
Only $e_1,\ldots,e_j$ occur in $h_j$, and $(-1)^{j-1}e_j$ is its linear
term.  Hence, the first $N-1$ rows of the Jacobian give lower triangular block with 
diagonal 
\[
 \diag(1,-1,\ldots,(-1)^{N-2}),
\]
with a zero block in the higher variables.

Now, the column expansions, after applying $\pi_{2N-1}$, are
\[
 \pi_{2N-1}(G_{1^r})=\sum_{m=r}^{2N-1}(-1)^{m-r}\binom{m-1}{r-1}e_m.
\]
For the remaining $N$ functions $t,G_{1^2},\ldots, G_{1^N}$ and variables
$e_N,\ldots,e_{2N-1}$, the entries are
\[
 \frac{\partial t}{\partial e_m}=(-1)^m,\qquad
 \frac{\partial G_{1^{k+1}}}{\partial e_m}
 =(-1)^{m-k-1}\binom{m-1}{k},
 \qquad 1\leq k\leq N-1.
\]
After multiplying the row corresponding to $G_{1^{k+1}}$ by $(-1)^{k+1}$ and the column corresponding to $e_m$ by $(-1)^m$, this square block becomes the following binomial matrix 
\begin{equation*}\label{eq:binomialblock}
 B=\left[\binom{m-1}{k}\right]_{
 \substack{0\leq k\leq N-1\\N\leq m\leq 2N-1}}.
\end{equation*}
%Since $k!\binom{a}{k}$ is $a^k$ plus lower-degree terms in $a$, elementary row operations turn $B$ into a Vandermonde matrix with distinct
%elements $N-1,N,\ldots,2N-2$.  
It is an easy exercise (e.g. using Lindstr\"om--Gessel--Viennot lemma and Vandermonde expansion) to show that in fact $\det B = 1$ and hence it is nonsingular.

%It remains to replace \eqref{eq:intermediate} by the actual rows.  The single-row expansion and Pieri rule give
%\[
% G_n-G_{n+1}=t h_n,
%\]
%and hence
%\begin{equation}\label{eq:rowriemann}
% G_1=1-t,\qquad
% G_n=1-t\sum_{j=0}^{n-1}h_j,\qquad n\geq 1.
%\end{equation}
%The transformation from $(t,h_1,\ldots,h_{N-1})$ to $(G_1,\ldots,G_N)$ is triangular, with diagonal $-1,-t,\ldots,-t$.  At the origin $t=1$, so its Jacobian determinant is nonzero.  
Using Lemma~\ref{lem:jacobian} we therefore get algebraic independence of the truncated row/column family.
%Every finite subset of the entire union is contained in such an initial segment, and any polynomial relation survives application of $\pi_M$.
This proves Proposition~\ref{thm:A} over $\mathbb Q$,  %Clearing denominators converts a rational relation to an integral one, and the converse is immediate.  
and subsequently over $\mathbb Z$ as well.
\end{proof}
  
\section{The localized ring is Laurent polynomial}\label{sec:localization}

%\subsection{Localized generation}

We now prove that every $G_\lambda$ belongs to the ring generated by the
rows, columns, and $t^{-1}$.  %This is the second input to Theorem~\ref{thm:B}.

%The Pieri rule gives %for \eqref{eq:rowexp} gives
%\[
% e_jh_n=s_{(n,1^j)}+s_{(n+1,1^{j-1})}.
%\]
%with invalid partitions interpreted as zero.  
Using \eqref{eq:rowdiff}
%From expansion \eqref{eq:rowexp} we obtain %and \eqref{eq:t} yield
%\begin{equation}\label{eq:rowdiff}
% t h_n= G_{n}-G_{{n+1}}, \qquad 
%\end{equation}
%Consequently,
%\begin{equation}\label{eq:hmembership}
% h_n=t^{-1}(G_{n}- G_{{n+1}}),
%\end{equation}
and the known recurrences
\[
 e_n=\sum_{j=1}^{n}(-1)^{j-1}h_je_{n-j},\qquad n\geq1,
\]
show that all $h_n$ and $e_n$ belong to the ring
\[
 \cA:=\mathbb Z[G_n, G_{1^n},t^{-1}:n\geq1].
\]
The next formula reduces the entries in determinantal formulas \eqref{eq:JT} to
column elements and elementary symmetric functions.

\begin{lemma}\label{lem:straightening}
For every $r\geq1$ and $p\in\mathbb Z$, we have 
\begin{equation}\label{eq:straightening}
 F^{(r)}_{p}=\sum_{\ell=1}^{r}(-1)^{p-\ell}
 \binom{r-p}{r-\ell} \left(G_{1^\ell}- \pi_{p-1}(G_{1^{\ell}}) \right) %D_{\ell,p}
 +\mathbf{1}_{p \le 0}\, (-1)^p\binom{r-p-1}{r-1},
\end{equation}
  where $\pi_{p-1}(G_{1^{\ell}}) = 0$ for $p \le \ell$. 
In particular, $F^{(r)}_{p} \in \cA$.
\end{lemma}

\begin{proof}
%For $m\geq1$, we have the known binomial identity
%\begin{equation}\label{eq:vandermonde}
% \binom{m-p+r-1}{r-1}
% =\sum_{\ell=1}^{r}
% \binom{m-1}{\ell-1}\binom{r-p}{r-\ell}.
%\end{equation}
For $m\geq1$ and $m\geq p$, using the expansions %\eqref{eq:Cexpand} 
  $$
   G_{1^{\ell}} %=B_{r,r}
  =\sum_{m\geq \ell}(-1)^{m-\ell}\binom{m-1}{\ell-1}e_m, \qquad G_{1^{\ell}} - \pi_{p-1}(G_{1^{\ell}}) = \sum_{m \ge \max(p, \ell)} (-1)^{m-\ell}\binom{m-1}{\ell-1}e_m
$$
  into the right
side of \eqref{eq:straightening} which then gives
\begin{align*}
&\sum_{\ell=1}^{r}(-1)^{p-\ell}
 \binom{r-p}{r-\ell} \sum_{m \ge \max(p, \ell)} (-1)^{m-\ell}\binom{m-1}{\ell-1}e_m %D_{\ell,p}
 +\mathbf{1}_{p \le 0}\, (-1)^p\binom{r-p-1}{r-1} = \\
  &\sum_{k \ge 0} (-1)^k e_{p+k} \sum_{\ell = 1}^r  \binom{p+k-1}{\ell - 1}\binom{r - p}{r - \ell} = \sum_{k \ge 0} (-1)^k \binom{k + r - 1}{r-1} e_{p+k} = F^{(r)}_{p},
\end{align*}
  where we  used the known binomial identity 
$
 \binom{m-p+r-1}{r-1}
 =\sum_{\ell=1}^{r}
 \binom{m-1}{\ell-1}\binom{r-p}{r-\ell},
$
which holds for $m \ge 1$. 
%After \eqref{eq:vandermonde}, the coefficient of $e_m$, including its sign, is precisely that of $e_m$ in \eqref{eq:Bdef}.  The terms $\pi_{p-1}(G_{1^{\ell}})$ remove exactly the terms with $m<p$, and terms with $\ell>m$ vanish in \eqref{eq:vandermonde}.
When $p\leq0$, the only remaining term is $e_0=1$ in \eqref{eq:Bdef}, whose coefficient is exactly $(-1)^p\binom{r-p-1}{r-1}$.
This proves \eqref{eq:straightening}.  The elements $\pi_{p-1}(G_{1^{\ell}})$ are
finite integral combinations of $e_m$, and therefore $G_{1^{\ell}} - \pi_{p-1}(G_{1^{\ell}})\in \cA$ by \eqref{eq:rowdiff}. %; $\varepsilon_{r,p}$ is an integer.
\end{proof}

%\subsection{The free generators}

\begin{proof}[Proof of Theorem~\ref{thm:B}]
From Proposition~\ref{thm:A}, the row and column elements are independent before localization.  
After replacing $G_1$ by $t=1-G_1$,
Proposition~\ref{thm:A} gives independent coordinates
\[
 t,G_2,G_3,\ldots,G_{1^2}, G_{1^3},\ldots
\]
on $\Gamma_t$.  
%Relative to these coordinates, the change to
%\[
% t^{-1},G_1,G_2,\ldots,G_{1^2},\ldots
%\]
%has, for every finite initial segment, a triangular Jacobian with nonzero diagonal entries: the first two entries are $-t^{-2}$ and $-1$, and all remaining transformation entries are trivial.  
%Hence the shown  generators are algebraically independent over $\mathbb Q$, and therefore also over $\mathbb Z$.
The Jacobi--Trudi-type determinant \eqref{eq:JT} is finite, so
Lemma~\ref{lem:straightening} implies that $G_\lambda\in\cA$ for all $\lambda$.  
  Hence we have  
  %Since $\cA\subseteq\Gamma_t$, it follows that
%\begin{equation}\label{eq:localizedgeneration}
% \Gamma_t=\cA,
%\end{equation}
  %Equality \eqref{eq:localizedgeneration} says that these 
  %and %the elements $\{t^{\pm 1}, G_{n}, G_{1^n} : n \ge 2 \}$ generate
%$\Gamma_t$. 
%  Hence 
  $$
\cA = \Gamma_t = \mathbb{Z}[t^{\pm 1}, G_{n}, G_{1^n} : n \ge 2]
  $$
with algebraically independent elements. 
%  In particular, $\Gamma_t$ is a unique factorization domain.
This completes the
proof of Theorem~\ref{thm:B}.  
\end{proof}

\section{The unlocalized ring is not polynomial}\label{sec:nonpoly}

%We use the notation $G_{21}=G_{(2,1)}$ and $G_{22}=G_{(2,2)}$.

%\subsection{\texorpdfstring{$t$}{t} is not prime}
\begin{lemma}
The element $t = 1 - G_1$   is not prime in $\Gamma$. 
\end{lemma}
\begin{proof}
The following exact identity holds in $\Gamma$:
\begin{equation}\label{eq:factor}
 (G_2-1)(G_{1^2}-1)=t(2-t-G_{21}-G_{22}).
\end{equation}
%Indeed, Buch's identity \cite[Section~9]{Buch}
%\begin{equation}\label{eq:Buch22}
% tG_{22}=G_1 G_2+ G_1 G_{1^2}- G_2 G_{1^2}- G_1^3,
%\end{equation}
%together with
%\[
% G_{21}= G_2+ G_{1^2}-G_1^2,\qquad
% G_1 G_{21}=tG_{22}+ G_2 G_{1^2},
%\]
%gives \eqref{eq:factor} by direct substitution.  Equivalently, its
%right-hand side may be written
%\[
% t\bigl(3- G_2- G_{1^2}-3t+t^2-G_{22}\bigr).
%\]
Thus $t$ divides the product $(G_2-1)(G_{1^2}-1)$.
We show that it divides neither factor.  First, restriction of symmetric
functions to one variable $a$ gives a ring homomorphism
$\phi:\Gamma\to\mathbb Z[a]$ satisfying
\[
 \phi(G_n)=a^n\quad(n\geq1),\qquad
 \phi(G_{1^2})=0,\qquad \phi(t)=1-a.
\]
If $G_{1^2}-1=tg$ for some $g\in\Gamma$, then
$-1=(1-a)\phi(g)$ in $\mathbb Z[a]$, which is impossible.  Hence,
\begin{equation}\label{eq:Cnd}
 G_{1^2}-1\notin t\Gamma.
\end{equation}
%The expansion \eqref{eq:Cexpand} gives
%\[
% \sum_{r\geq1} G_{1^r}=e_1=h_1.
%\]
Using the identity $\sum_{r \ge 0} G_{1^r}  = 1 + h_1$ which is a direct consequnce of columns expansions and \eqref{eq:rowdiff} we obtain
\begin{equation*}\label{eq:telescope}
 t\sum_{r\geq0} G_{1^r}=t+th_1=t+G_1-G_2=1-G_2.
\end{equation*}
If $G_2-1=tg$ for some $g\in\Gamma$, then 
one would have
\[
 g=-\sum_{r\geq0} G_{1^r}. %=-\sum_{r\geq0}G_{(1^r)}.
\]
The right side expands infinitely in the $G_\lambda$-basis, while $g \in \Gamma$, a contradiction.  Therefore,
\begin{equation}\label{eq:Rnd}
 G_2-1\notin t\Gamma.
\end{equation}
Combining \eqref{eq:factor}, \eqref{eq:Cnd}, and \eqref{eq:Rnd} proves
that $t$ is not prime in $\Gamma$.
\end{proof}

%\subsection{\texorpdfstring{$t$}{t} is irreducible}

\begin{lemma}
The element $t$ is irreducible in $\Gamma$. 
\end{lemma}
\begin{proof}
By Theorem~\ref{thm:B} %, and alternatively by replacing $G_1$ with $t$,
\[
 \Gamma_t=\mathbb Z[t^{\pm1},G_2,G_3,\ldots,G_{1^2}, G_{1^3},\ldots]
\]
is a Laurent polynomial ring in independent coordinates.  Its units are
precisely $\pm t^m$ for $m\in\mathbb Z$. %; this remains true with infinitely many coordinates because a given unit uses only finitely many of them.

Suppose $t=ab$ in $\Gamma$.  Both factors are units in $\Gamma_t$, so
\[
 a=\pm t^k,\qquad b=\pm t^\ell,\qquad k+\ell=1.
\]
No negative power of $t$ belongs to $\Gamma$: applying $\phi$ to such a
power would produce $(1-a)^m$ with $m<0$, which is not a polynomial.
Therefore $k,\ell\geq0$, and $\{k,\ell\}=\{0,1\}$.  One factor is $\pm1$
and the other is $\pm t$, proving that $t$ is irreducible in $\Gamma$.
\end{proof}

%\subsection{Conclusion}

\begin{proof}[Proof of Theorem~\ref{thm:C}]
  Any polynomial ring over $\mathbb Z$ is a 
%For any set $I$, the polynomial ring $\mathbb Z[X_i:i\in I]$ is a 
  unique factorization domain. %UFD:
%a divisibility statement involves only finitely many variables, so the usual finite-variable Gauss lemma applies.  
  In particular, every
irreducible element of such a ring is prime.
By the above lemmas, our $t\in\Gamma$ is irreducible but not prime.  Hence, no
$\mathbb Z$-algebra isomorphism from $\Gamma$ to a polynomial ring on any
set of indeterminates can exist.  This proves Theorem~\ref{thm:C}. %in full generality, including infinite generating sets.
\end{proof}

\section{Concluding remarks}

\subsection{Ring theorem}
The property that $\Gamma$ is a ring with basis $\{G_{\lambda} \}$ is quite nontrivial (as $G_{\lambda} \in \widehat\Lambda$) and it was proved in \cite{Buch} via explicit Littlewood--Richardson-type rule for structure constants of $G_{\lambda}$. Another proof of this ring theorem via Cauchy identities and dual symmetric functions was given in \cite{yel19}. 

\subsection{Hopf algebra}
There is another structural distinction between $\Gamma$ and $\Gamma_t$ noted in \cite{Buch}: with a coproduct $\Gamma$ is a bialgebra, while $\Gamma_t$ is a Hopf algebra with antipode mapping $t$ to $t^{-1}$. 

\subsection{Rectangle conjecture}
In \cite{Buch} Buch also posed another related conjecture that $G_{\lambda}$ is a polynomial in $G_{R}$ for rectangular partitions $R \subset \lambda$. This conjecture would also give a different proof that $G_{\lambda}$ is a polynomial in $\{t^{-1}, G_{n}, G_{1^n}\}$. Some progress on the rectangle conjecture was made by Allman \cite{allman}. 

\subsection{Positive specializations}
 Positive specialzations of stable Grothendieck polynomials were studied in \cite{yel20}. Since $\Gamma$ is not a polynomial ring, describing its positive specializations requires some technicalities which do not arise in the case of positive specializations for $\Lambda$. On the other hand, positive specializations of localization $\Gamma_t$ can be described by specializing values on $t$, row and column elements.

\subsection{Other families and extensions} 
It would be interesting to establish similar structural properties for inhomogeneous $q$-Whittaker functions, see \cite{gy}, which is an interesting $q$ extension of stable Grothendieck polynomials. 

\medskip

\subsection*{AI disclosure}
We developed the working ideas and proof strategies, while complete proofs were obtained with AI assistance. 
We have fully verified the outputs, 
corrected inconsistencies, and rewritten the generated arguments.
We wrote the text and provided all context.

\end{document}